\documentclass[11pt]{article}
\usepackage[margin=1in]{geometry}
\usepackage{amsmath,amssymb,amsthm,mathtools}
\usepackage{booktabs}
\usepackage{enumitem}
\usepackage[hidelinks]{hyperref}

\newtheorem{theorem}{Theorem}[section]
\newtheorem{lemma}[theorem]{Lemma}
\newtheorem{proposition}[theorem]{Proposition}

\theoremstyle{definition}
\newtheorem{definition}[theorem]{Definition}
\theoremstyle{remark}

\DeclareMathOperator{\nint}{nint}
\DeclareMathOperator{\diag}{diag}
\DeclareMathOperator{\dist}{dist}
\DeclareMathOperator{\CapBody}{Cap}

\title{Sharp Layer Counts for Ellipsoid--Slab Bodies after\\
Nearest-Plane Failure in Every Dimension}
\author{Xinyue Liu\thanks{Email: \texttt{liuxinyue743@gmail.com}}\\
\small Institute of Nuclear and New Energy Technology, Tsinghua University, Beijing 100084, China}
\date{December 2026}

\begin{document}
\maketitle

\begin{abstract}
Consider a rational positive-definite quadratic sublevel set on a full-rank
affine lattice coset in $\mathbb{R}^d$, intersected with a closed coordinate
slab. We count the integer levels selected by a fixed $\delta=3/4$ LLL--Babai
branching rule when the Babai nearest-plane point lies strictly outside the
inner ellipsoid of the clamped ellipsoid--slab body. Standard nearest-plane and
cap-diameter bounds give
$L_Z^{(d)*}\le L_R^{(d)*}\le L_d:=\lceil\sqrt{8(2^d-1)}\,\rceil$, where
$L_R^{(d)*}$ and $L_Z^{(d)*}$ denote the maximum numbers of real-intersecting
and lattice-occupied levels. In the plane it is known that
$L_Z^{(2)*}=4<5=L_R^{(2)*}=L_2$. Here we prove that $L_Z^{(d)*}=L_R^{(d)*}=L_d$
for every $d\ge3$, making dimension two the sole exception. The bound is
attained for $d\ge4$ by two-step lattice walks on a slab face and for $d=3$ by
a separate rational construction; for all $d\ge3$, strictly interior designs
achieve $L_d$ across eight standard LLL and Babai conventions.
\end{abstract}

\noindent\textbf{Keywords:} LLL reduction; Babai nearest plane; lattice
hyperplanes; arithmetic width.\par
\noindent\textbf{2020 MSC:} 11H06, 52C07, 90C10.

\section{Introduction}

Fixed-dimension integer programming algorithms of Lenstra
type~\cite{Lenstra1983,Kannan1987,Eisenbrand2010} approximate the feasible body
by concentric ellipsoids, apply Lenstra--Lenstra--Lov\'asz
reduction~\cite{LLL1982} to the induced metric, and round the ellipsoid center
by Babai's nearest-plane rule~\cite{Babai1986}. When the resulting lattice
point misses the inner ellipsoid, all feasible lattice points lie on boundedly
many parallel lattice hyperplanes orthogonal to the last reduced dual vector.
For a planar quadratic sublevel set sliced by a closed slab,~\cite{Liu2026}
showed that five levels can meet the real body while at most four contain
lattice points ($L_Z^{(2)*}=4<5=L_R^{(2)*}$).

In this paper we determine the sharp constants in all dimensions $d\ge3$.
Define $S_d=\sqrt{8(2^d-1)}$ and $L_d=\lceil S_d\rceil$. Above dimension two,
the integer count matches the real count in every dimension.

\begin{theorem}
\label{thm:sharp-counts}
Under the baseline $\delta=3/4$ LLL--Babai rule of Section~\ref{sec:setup},
$L_R^{(d)*}=L_d$ for all $d\ge2$ and $L_Z^{(d)*}=L_d$ for all $d\ge3$, whereas
$L_Z^{(2)*}=4=L_2-1$~\cite{Liu2026}; every supremum is attained by an explicit
rational input. Moreover, for every $d\ge3$ there exist attaining rational
inputs with $J_Z=J_R$ having no rounding ties and no Lov\'asz equalities, so
both sharp constants are identical across all eight LLL and Babai convention
variants of Lemma~\ref{lem:lll-estimates}.
\end{theorem}

\begin{table}[ht]
\centering
\small
\begin{tabular}{lrrrrrrrrrrr}
\toprule
$d$ & 2 & 3 & 4 & 5 & 6 & 7 & 8 & 9 & 10 & 11 & 12 \\
\midrule
$L_R^{(d)*}$ & 5 & 8 & 11 & 16 & 23 & 32 & 46 & 64 & 91 & 128 & 181 \\
$L_Z^{(d)*}$ & 4 & 8 & 11 & 16 & 23 & 32 & 46 & 64 & 91 & 128 & 181 \\
\bottomrule
\end{tabular}
\caption{Exact layer constants for $2\le d\le12$ ($d=2$ from~\cite{Liu2026};
for odd $d\ge3$, $L_d=2^{(d+3)/2}$).}
\label{tab:sharp-values}
\end{table}

The upper bound $L_Z^{(d)*}\le L_R^{(d)*}\le L_d$ (Section~\ref{sec:setup})
combines Babai's nearest-plane inequality~\cite{Babai1986,Galbraith2012} with
the strict diameter bound $<4\sqrt{2}$ for normalized ellipsoid--slab
caps~\cite{Liu2026}. After inverting the reduction map on normalized parameter
tuples in Section~\ref{sec:inverse-map}, Section~\ref{sec:families} constructs
attaining families for all $d\ge4$: we place $p_B$ on the widest slab face of
the normalized cap with cap axis orthogonal to $b_d^*$, and choose the last two
reduced basis vectors so that a lattice walk advancing through consecutive
selected levels alternates between just two projections in $b_d^{*\perp}$.
Elementary congruences modulo~$8$ and the exclusion of $x^2+15=2^t$ ($t\ge7$)
keep all $L_d$ levels inside the cross-section for every $d\ge4$, while
Nagell's theorem on $x^2+7=2^t$~\cite{Nagell1961} identifies $d=4,6,14$ as the
dimensions where the odd-$L_d$ inequality is tight; $d=3$ requires a separate
rational construction given in Section~\ref{sec:dim-three}.
Section~\ref{sec:dichotomy} contrasts the directional reach along $b_d^*$ for
$d=2$ and $d\ge3$.

\section{Setup, normal form, and the upper bound}
\label{sec:setup}

Fix $d\ge2$, write $u_1,\dots,u_d$ for the coordinate basis of $\mathbb{R}^d$
(with $q_1=u_1^T q$), and set $\nint(x)=\lfloor x+1/2\rfloor$. An input tuple
$I=(M,r_0,c_0,q_0,K,A_0,B_0)$ comprises a symmetric positive-definite matrix
$M\in\mathbb{Q}^{d\times d}$, $r_0\in\mathbb{Q}^d$, $c_0\in\mathbb{Q}$,
$q_0\in\mathbb{Z}^d$, $K\in\mathbb{Z}^{d\times d}$ with $\det K\ne0$, and
integers $A_0\le B_0$. Let $F(q)=q^T M q+2r_0^T q+c_0$ on the lattice coset
$q_0+K\mathbb{Z}^d$. The branching procedure runs in eight steps:
\begin{enumerate}[leftmargin=2em,itemsep=2pt,topsep=4pt,label=\textbf{\arabic*.}]
\item \emph{Square completion:} Put $q_c=-M^{-1}r_0$ and
$R=r_0^T M^{-1}r_0-c_0$. Requiring $R>0$, set $Q=M/R$,
$\sigma^2=u_1^T Q^{-1}u_1$, and $q_{c,1}=u_1^T q_c$; then
$\{F\le0\}=\{(q-q_c)^T Q(q-q_c)\le1\}$ has $q_1$-projection
$[q_{c,1}-\sigma,q_{c,1}+\sigma]$.
\item \emph{Exact slab clamp:} Set
$A=\max\{A_0,\lceil q_{c,1}-\sigma\rceil\}$ and
$B=\min\{B_0,\lfloor q_{c,1}+\sigma\rfloor\}$ from $\sigma^2\in\mathbb{Q}$.
Requiring $A<B$, define $\mathcal{C}=\{q\in\mathbb{R}^d:F(q)\le0,\ A\le q_1\le B\}$,
which contains the same points of $q_0+K\mathbb{Z}^d$ as
$\{F\le0,\ A_0\le q_1\le B_0\}$ because $q_1\in\mathbb{Z}$ on $q_0+K\mathbb{Z}^d$.
\item \emph{Rational inner ellipsoid~\cite[Sect.~2]{Liu2026}:} Put
$p_s=\frac{A+B}{2}-q_{c,1}$, $\sigma^2 h_s^2=\frac{(B-A)^2}{4}>0$, and
$s_s^2=\frac{\sigma^2-p_s^2}{4\sigma^2}>0$ (since $|p_s|<\sigma$), and define
rational $q_E=q_c+\frac{p_s}{\sigma^2}Q^{-1}u_1$ and
$H_E=\frac{Q}{s_s^2}+(\frac{1}{\sigma^2 h_s^2}-\frac{1}{\sigma^2 s_s^2})u_1 u_1^T$.
\item \emph{Pull-back:} Set $z_E=K^{-1}(q_E-q_0)$, $H_z=K^T H_E K$, and
$G=DH_z\in\mathbb{Z}^{d\times d}$, where $D\in\mathbb{Z}_{>0}$ is the least
common multiple of the denominators of $H_z[i,j]$ ($1\le i\le j\le d$).
\item \emph{LLL reduction ($\delta=3/4$):} Start with $U=I_d$ having columns
$b_1,\dots,b_d$ and $G$-Gram--Schmidt quantities $(\mu_{ij},\beta_i)$. Setting
$k:=2$, repeat while $k\le d$: replace $b_k:=b_k-\nint(\mu_{k,k-1})b_{k-1}$; if
$\beta_k\ge(\frac{3}{4}-\mu_{k,k-1}^2)\beta_{k-1}$, replace
$b_k:=b_k-\nint(\mu_{k,l})b_l$ for $l=k-2,\dots,1$ in descending order and set
$k:=k+1$, otherwise swap $(b_{k-1},b_k):=(b_k,-b_{k-1})$ and set
$k:=\max(2,k-1)$. Write $\alpha_i=\beta_i/D$.
\item \emph{Babai nearest plane:} For $i=d,d-1,\dots,1$, let $\theta_i$ be the
$b_i^*$-coefficient of $z_E-\sum_{l>i}N_l b_l$ in the $G$-orthogonal
Gram--Schmidt basis $b_1^*,\dots,b_d^*$ of $U$, and set $N_i=\nint(\theta_i)$,
$e_i=\theta_i-N_i$, and $p_B=UN$.
\item \emph{Strict failure:} Require $E_B:=(p_B-z_E)^T H_z(p_B-z_E)>1$.
\item \emph{Branching functional:} Put $w=U^{-T}u_d\in\mathbb{Z}^d$, with level
index $j(z)=w^T z-N_d$ on $\mathbb{R}^d$ and $j(q)=w^T K^{-1}(q-q_0)-N_d$ in
ambient coordinates.
\end{enumerate}

Call $I$ \emph{admissible} when $R>0$, $A<B$, and $E_B>1$. For admissible $I$
define $J_R(I)=\{j\in\mathbb{Z}:\mathcal{C}\cap\{j(q)=j\}\ne\emptyset\}$,
$J_Z(I)=\{j(z):z\in\mathbb{Z}^d,\ q_0+Kz\in\mathcal{C}\}\subseteq J_R(I)$, and
their suprema $L_R^{(d)*}=\sup_I |J_R(I)|$ and $L_Z^{(d)*}=\sup_I |J_Z(I)|$.
When $d=2$, the baseline rule satisfies the half-open output contract
$\mu_{21},e_i\in[-1/2,1/2)$ of~\cite[Sect.~2]{Liu2026}, and the planar example
of~\cite[Sect.~7, App.]{Liu2026} has $E_B=33/32$ and attains $L_Z^{(2)*}=4$ and
$L_R^{(2)*}=5$. Although downward half-integer rounding gives $E_B=11/32<1$ on
that example, the upper bounds $|J_Z|\le4$ and $|J_R|\le5$ still hold under all
eight variants below by Proposition~\ref{prop:general-bound} and the
closed-domain relaxation $\mu_{21},e_i\in[-1/2,1/2]$
in~\cite[Sects.~4--7]{Liu2026}.

For $0<\rho\le\lambda\le1$, define the model cap
$\CapBody_d(\lambda,\rho)=\{(X,Y)\in\mathbb{R}\times\mathbb{R}^{d-1}:|X|\le1,\
|Y|^2\le4(1-\lambda X)(1+\rho X)\}$ with \emph{axis} along $X$. Since
$1-X\le1-\lambda X$ and $1+X\le4(1+\rho X)$ on $[0,1]$, while
$1+X\le1+\rho X$ and $1-X\le4(1-\lambda X)$ on $[-1,0]$, the unit ball
$X^2+|Y|^2\le1$ always lies inside $\CapBody_d(\lambda,\rho)$.

\begin{lemma}[Cap normal form and strict diameter]
\label{lem:cap-form}
Assume $R>0$ and $A<B$, and set $m_s=p_s/\sigma$, $h_s=(B-A)/(2\sigma)$, and
$\Pi=Q-u_1 u_1^T/\sigma^2$.
\begin{enumerate}[label=(\alph*),itemsep=1pt,topsep=3pt]
\item $\Pi$ is positive semidefinite of rank $d-1$ with kernel
$\mathbb{R}Q^{-1}u_1$, and $|m_s|<1$. For any $N_\Pi\in\mathbb{R}^{(d-1)\times d}$
satisfying $N_\Pi^T N_\Pi=\Pi$, the affine bijection
$\Phi(q)=(u_1^T(q-q_E)/(\sigma h_s),\,N_\Pi(q-q_E)/s_s)$ is an isometry from
$(\mathbb{R}^d,H_E)$ onto Euclidean $\mathbb{R}^d$ mapping $\mathcal{C}$ (after
$X\mapsto-X$ if $m_s<0$) onto $\CapBody_d(\lambda,\rho)$, where $m=|m_s|$,
$h=h_s$, $\lambda=h/(1-m)$, $\rho=h/(1+m)$, and $0<\rho\le\lambda\le1$.
\item Any two points $P_1,P_2\in\CapBody_d(\lambda,\rho)$ satisfy
$|P_1-P_2|^2<32$.
\end{enumerate}
\end{lemma}

\begin{proof}
(a) In the $Q$-metric, Cauchy--Schwarz gives $(u_1^T v)^2\le\sigma^2 v^T Qv$
with equality on $\mathbb{R}Q^{-1}u_1$. Clamping forces
$-1\le(A-q_{c,1})/\sigma<(B-q_{c,1})/\sigma\le1$, so their midpoint $m_s$ and
half-width $h_s>0$ obey $m+h\le1$ and $|m_s|<1$. Moreover,
$H_E=\Pi/s_s^2+u_1 u_1^T/(\sigma^2 h_s^2)$ equals the Gram matrix of the linear
part of $\Phi$ and is positive definite as $\mathbb{R}Q^{-1}u_1\cap u_1^\perp=\{0\}$.
Putting $x=u_1^T(q-q_c)/\sigma=m_s+h_s X$ and noting $q_E-q_c\in\ker N_\Pi$, we
obtain $F(q)\le0\iff x^2+|N_\Pi(q-q_E)|^2\le1\iff
|Y|^2\le4(1-x^2)/(1-m_s^2)=4(1-\lambda X)(1+\rho X)$ (with $X\mapsto-X$ when
$m_s<0$), while $A\le q_1\le B$ becomes $|X|\le1$.

(b) Write $g(X)=\sqrt{(1-\lambda X)(1+\rho X)}$ and $X_1=u+v$, $X_2=u-v$ with
$|u|+|v|\le1$~\cite{Liu2026}. Then
$|P_1-P_2|^2\le4v^2+4(g(X_1)+g(X_2))^2\le4v^2+8(g(X_1)^2+g(X_2)^2)
=4v^2+16-16(\lambda-\rho)u-16\lambda\rho(u^2+v^2)$, which is $\le4v^2+16\le20$
for $u\ge0$, and strictly less than
$4v^2+16+16|u|\le4v^2+16+16(1-|v|)=32-4|v|(4-|v|)\le32$ for $u<0$ since
$\lambda-\rho<1$.
\end{proof}

Alongside Steps 5--6, consider the eight convention variants formed by choosing
upward vs.\ downward half-integer rounding ($\lfloor x+1/2\rfloor$ vs.\
$\lceil x-1/2\rceil$), unconditional size reduction vs.\ reducing only when
$|\mu_{k,l}|>1/2$, and signed vs.\ unsigned column swaps
($(b_{k-1},b_k)\mapsto(b_k,\mp b_{k-1})$).

\begin{lemma}[Reduced-basis and Babai estimates]
\label{lem:lll-estimates}
For every positive-definite $G\in\mathbb{Z}^{d\times d}$, all eight variants of
Steps~5--6 terminate with $\det U=\pm1$ ($\det U=1$ and $\mu_{ij},e_i\in[-1/2,1/2)$
in the baseline version) and satisfy $|\mu_{ij}|\le1/2$ ($j<i$),
$\beta_k\ge(\frac{3}{4}-\mu_{k,k-1}^2)\beta_{k-1}$, and $|e_i|\le1/2$. Further,
$z_E-p_B=\sum_{i=1}^d e_i b_i^*$, $E_B=\sum_{i=1}^d\alpha_i e_i^2$,
$w=U^{-T}u_d$ is primitive, $z-z_E=\sum_{i=1}^d y_i b_i^*$ has $y_d=j(z)-e_d$,
$w^T H_z^{-1}w=1/\alpha_d$, and
\[
 E_B\le\alpha_d\Bigl(\frac{2^d-2}{4}+e_d^2\Bigr)\le\frac{2^d-1}{4}\alpha_d,
 \qquad\text{whence }E_B>1\implies\alpha_d>\frac{4}{2^d-1}.
\]
\end{lemma}

\begin{proof}
The integer Gram determinants $\delta_i=\prod_{l\le i}\beta_l\in\mathbb{Z}_{>0}$
are invariant under size reductions, whereas a swap at index $k$ replaces
$\delta_{k-1}$ by $\delta_{k-2}(\beta_k+\mu_{k,k-1}^2\beta_{k-1})<\frac{3}{4}\delta_{k-1}$
under either swap sign, bounding the number of swaps via $\prod_{i<d}\delta_i$
and yielding the reduced bounds~\cite{LLL1982}. Since
$b_i\in b_i^*+\sum_{l<i}\mathbb{R}b_l^*$, Step~6 gives
$z_E-p_B=\sum_{i=1}^d e_i b_i^*$ and $E_B=\sum_i\alpha_i e_i^2$. Primitivity of
$w$ follows from $\det U^{-1}=\pm1$. For $z=Un$, both $w^T z$ and the
$b_d^*$-coefficient of $z$ equal $n_d$, so $y_d=n_d-(N_d+e_d)=j(z)-e_d$. Writing
$U^T GU=L\diag(\beta)L^T$ with $L$ unit lower triangular, $L^{-1}u_d=u_d$ yields
$w^T G^{-1}w=(L^{-1}u_d)^T\diag(\beta)^{-1}(L^{-1}u_d)=1/\beta_d$ and thus
$w^T H_z^{-1}w=1/\alpha_d$. Lastly, $\alpha_k\ge\frac{1}{2}\alpha_{k-1}$ gives
$\alpha_i\le2^{d-i}\alpha_d$, and $|e_i|\le1/2$ bounds
$E_B$~\cite{Babai1986,Galbraith2012}.
\end{proof}

\begin{proposition}[General upper bound]
\label{prop:general-bound}
Under each of the eight variants, every admissible input satisfies
$|J_Z(I)|\le|J_R(I)|\le L_d$.
\end{proposition}

\begin{proof}
By Lemma~\ref{lem:cap-form}, $z\mapsto\Phi(q_0+Kz)$ is an isometry from
$(\mathbb{R}^d,H_z)$ onto $\mathbb{R}^d$, giving $\|z-z'\|_{H_z}<4\sqrt{2}$ on
$K^{-1}(\mathcal{C}-q_0)$. Cauchy--Schwarz and Lemma~\ref{lem:lll-estimates}
yield $|w^T(z-z')|\le\|z-z'\|_{H_z}(w^T H_z^{-1}w)^{1/2}<4\sqrt{2}/\sqrt{\alpha_d}<S_d$,
so any two integers in $J_R(I)$ differ by at most $L_d-1$.
\end{proof}

\section{Inverting the reduction map}
\label{sec:inverse-map}

\begin{definition}[Normalized design]
\label{def:model-tuple}
A \emph{normalized design} is a tuple $\Delta=(\alpha,\mu,e,c,\lambda,\rho)$
consisting of $\alpha\in\mathbb{Q}_{>0}^d$; rationals
$\mu_{ij}\in[-1/2,1/2)$ ($1\le j<i\le d$) obeying
$\alpha_k\ge(\frac{3}{4}-\mu_{k,k-1}^2)\alpha_{k-1}$ for $2\le k\le d$;
$e\in(\mathbb{Q}\cap[-1/2,1/2))^d$; $c\in\mathbb{Z}^d$ with $c_1\ne0$ such that
for the unit lower-triangular matrix $L$ ($L_{ij}=\mu_{ij}$ for $j<i$) and
$H=L\diag(\alpha)L^T$, $c^T H^{-1}c=\tau^2$ with $\tau\in\mathbb{Q}_{>0}$; and
rationals $0<\rho\le\lambda\le1$. Put $v=L^{-1}c$ and define the unit vector
$a\in\mathbb{R}^d$ by $a_j=v_j/(\tau\sqrt{\alpha_j})$.
\end{definition}

From $\Delta$ we build a rational input $I(\Delta)=(M,r_0,c_0,0,K,A,B)$ as
follows: set $z_E=L^{-T}e$, take the least $k_0\in\mathbb{Z}_{>0}$ making
$A:=k_0(c^T z_E-\tau)$ and $B:=k_0(c^T z_E+\tau)$ integral, and let
$K\in\mathbb{Z}^{d\times d}$ have rows $k_0 c^T,u_2^T,\dots,u_d^T$
($\det K=k_0 c_1\ne0$). Putting $\tau_q=k_0\tau$, $H_E=K^{-T}HK^{-1}$,
$q_E=Kz_E$, $m=\frac{\lambda-\rho}{\lambda+\rho}$,
$h=\frac{2\lambda\rho}{\lambda+\rho}$, $\sigma=\tau_q/h$, $s_*^2=(1-m^2)/4$, and
$\kappa=\tau_q^{-2}-(\sigma s_*)^{-2}$, define
\[
 M=s_*^2(H_E-\kappa u_1 u_1^T),\qquad
 q_c=q_E-\frac{m}{\sigma}M^{-1}u_1,\qquad
 r_0=-Mq_c,\qquad c_0=q_c^T Mq_c-1.
\]

\begin{lemma}[Exact realization and interior invariance]
\label{lem:inverse-map}
Applying Steps 1--8 to $I(\Delta)$ yields $R=1$, $(A,B)=(A_0,B_0)$, $H_z=H$,
$z_E=L^{-T}e$, $U=I_d$, $(\mu,\alpha)$, $N=0$, $e$,
$E_B=\sum_{i=1}^d\alpha_i e_i^2$, and $w=u_d$. Thus $I(\Delta)$ is admissible if
and only if $\sum_i\alpha_i e_i^2>1$, $j(z)=z_d$ for $z\in\mathbb{Z}^d$, and for
$y=L^T z-e$ and $P=\diag(\sqrt{\alpha})\,y$ ($\langle a,P\rangle=v^T y/\tau$),
$q=Kz$ belongs to $\mathcal{C}$ if and only if
\begin{equation}
 |\langle a,P\rangle|\le1\qquad\text{and}\qquad
 |P|^2-\langle a,P\rangle^2\le4\bigl(1-\lambda\langle a,P\rangle\bigr)
 \bigl(1+\rho\langle a,P\rangle\bigr).
 \label{eq:cap-membership}
\end{equation}
If $\Delta$ is \emph{strictly interior}, meaning $\mu_{ij},e_i\in(-1/2,1/2)$ and
every Lov\'asz inequality is strict, all eight variants of Steps 5--6 produce
the same $U=I_d$, $N=0$, and $e$.
\end{lemma}

\begin{proof}
Using $K^T u_1=k_0 c$, we get $t:=u_1^T H_E^{-1}u_1=\tau_q^2$,
$u_1^T q_E=(A+B)/2$, and $1-\kappa t=\tau_q^2/(\sigma^2 s_*^2)>0$. Hence
$\det(H_E-\kappa' u_1 u_1^T)=\det(H_E)(1-\kappa' t)>0$ for all $\kappa'$ between
$0$ and $\kappa$, so $M\succ0$, and Sherman--Morrison gives
$u_1^T M^{-1}u_1=t/(s_*^2(1-\kappa t))=\sigma^2$. Step~1 recovers $q_c$, $R=1$,
$Q=M$, $\sigma^2$, and $q_{c,1}=(A+B)/2-m\sigma$, whence
$B=q_{c,1}+(m+h)\sigma$ and $A=q_{c,1}+(m-h)\sigma$. Because
$0<\rho\le\lambda\le1$, $m+h=1-2\rho(1-\lambda)/(\lambda+\rho)\le1$ and
$m-h=-1+2\lambda(1-\rho)/(\lambda+\rho)\ge-1$, so Step~2 leaves $(A,B)$
unchanged and Steps 3--4 return $(q_E,H_E)$, $\lambda,\rho$, $z_E$, and
$H_z=H$. Since $G=L\diag(D\alpha)L^T$, $U=I_d$ already has Gram--Schmidt data
$(\mu,D\alpha)$ with $\nint(\mu_{k,l})=0$, so Step~5 exits with $U=I_d$; the
columns of $L^{-T}$ are $b_1^*,\dots,b_d^*$, so $z_E=\sum_i e_i b_i^*$ rounds to
$N=0$. Strict interiority eliminates all rounding ties and swaps under every
variant. Finally, Lemma~\ref{lem:cap-form}(a) ($m_s=m\ge0$) gives
$X=k_0 c^T(z-z_E)/\tau_q=v^T y/\tau=\langle a,P\rangle$ and
$X^2+|Y|^2=(z-z_E)^T H(z-z_E)=|P|^2$, which is~\eqref{eq:cap-membership}.
\end{proof}

\section{Extremal constructions for \texorpdfstring{$d\ge4$}{d >= 4}}
\label{sec:families}

Fix $d\ge4$. Both extremal families below use the common parameters
\begin{equation}
\begin{gathered}
 \mu_{i,i-1}=-\tfrac{1}{2}\ (2\le i\le d),\qquad \mu_{d,d-2}=\tfrac{1}{4},\qquad
 \mu_{ij}=0\ \text{otherwise},\\
 \alpha_i=2^{d-i}\alpha_d\ (1\le i\le d),\qquad
 e_i=-\tfrac{1}{2}\ (1\le i\le d-1),\qquad \lambda=1,
\end{gathered}
\label{eq:tridiag-base}
\end{equation}
so $\alpha_k=(\frac{3}{4}-\frac{1}{4})\alpha_{k-1}$. Decompose
$P=\diag(\sqrt{\alpha})(L^T z-e)=(p,P_d)$ with $p\in\mathbb{R}^{d-1}$, and set
$p_0=\frac{1}{2}(\sqrt{\alpha_1},\dots,\sqrt{\alpha_{d-1}})$,
$v_0=(0,\dots,0,-\frac{1}{4}\sqrt{\alpha_{d-2}},\frac{1}{2}\sqrt{\alpha_{d-1}})\in\mathbb{R}^{d-1}$,
and $\gamma_d=(2^d-2)/4$.

\begin{lemma}[Two-step walk projection]
\label{lem:walk-proj}
For every $j\in\mathbb{Z}$, the point
$z^{(j)}=(0,\dots,0,\lceil j/2\rceil,j)\in\mathbb{Z}^d$ satisfies $y_d=j-e_d$,
$p=p_0$ for even $j$, and $p=p_0+v_0$ for odd $j$, with
$|p_0|^2=\gamma_d\alpha_d$, $\langle p_0,v_0\rangle=0$, and
$|v_0|^2=\frac{3}{4}\alpha_d$.
\end{lemma}

\begin{proof}
Here $(L^T z^{(j)})_i$ is $0$ for $i\le d-3$,
$-\frac{1}{2}\lceil j/2\rceil+\frac{1}{4}j\in\{0,-1/4\}$ for $i=d-2$, and
$\lceil j/2\rceil-\frac{1}{2}j\in\{0,1/2\}$ for $i=d-1$; subtracting $e_i=-1/2$
yields $p$, and $\alpha_i=2^{d-i}\alpha_d$ gives the norms and orthogonality.
\end{proof}

\begin{lemma}[Arithmetic of $L_d$]
\label{lem:diophantine}\leavevmode\nopagebreak
\begin{enumerate}[label=(\alph*),itemsep=1pt,topsep=3pt,beginpenalty=10000]
\item For all $d\ge2$, $S_d=\sqrt{8(2^d-1)}$ is irrational, so $L_d-1<S_d<L_d$.
\item For odd $d\ge3$, $L_d=2^{(d+3)/2}$; hence $L_d$ odd forces $d$ even.
\item If $d\ge3$ and $L_d=2k+1$ is odd, then $k^2\le2^{d+1}-7$, with equality
if and only if $d\in\{4,6,14\}$.
\item If $d\ge4$ and $L_d$ is even, then $S_d^2-(L_d-1)^2\ge15$.
\end{enumerate}
\end{lemma}

\begin{proof}
(a) $S_d^2$ has $2$-adic valuation~$3$. (b) Put $T=2^{(d+3)/2}\ge8$; then
$(T-1)^2<T^2-8=S_d^2<T^2$. (c) From $(2k)^2<2^{d+3}-8$ we get
$k^2\le2^{d+1}-3$; working modulo~$8$ rules out $2^{d+1}-3,2^{d+1}-5,2^{d+1}-6$,
while $k^2=2^{d+1}-4$ implies $(k/2)^2=2^{d-1}-1\equiv3\pmod{4}$, leaving
$k^2\le2^{d+1}-7$. By Nagell's theorem~\cite{Nagell1961}, the positive solutions
of $x^2+7=2^t$ are $x\in\{1,3,5,11,181\}$; here $x\in\{5,11,181\}$ give
$d\in\{4,6,14\}$ ($L_d=11,23,363$), whereas $x\in\{1,3\}$ give $d\in\{2,3\}$
($L_3=8$ is even). (d) When $L_d$ is even, $S_d^2-(L_d-1)^2>0$ is
$\equiv7\pmod{8}$. If it equaled~$7$, $x=L_d-1$ would satisfy $x^2+15=2^t$ with
$t=d+3\ge7$; odd $t$ fails modulo~$3$ ($2^t\equiv2$), and even $t=2t'$ gives
$(2^{t'}-x)(2^{t'}+x)=15$, forcing $2^{t'}\in\{4,8\}$ and $t\in\{4,6\}$.
\end{proof}

\begin{proposition}[Even-$L_d$ family $D_d$]
\label{prop:even-layers}
For $d\ge4$ with $L_d=2k$ even, adjoin $\alpha_d=4/(2^d-2)$, $e_d=-1/2$,
$c=-u_1$, and $\rho=1/S_d^2$ to~\eqref{eq:tridiag-base}. The resulting design
$D_d$ is admissible with $\tau=1-2^{1-d}$, $a=-(p_0,0)$, and
$E_B=1+\alpha_d/4$, and every $z^{(j)}$ ($-k\le j\le k-1$) has $X=-1$ and
$|Y|^2<8(1-\rho)$ (so $Kz^{(j)}\in\mathcal{C}$), giving
$J_Z(I(D_d))=J_R(I(D_d))=\{-k,\dots,k-1\}$ and $|J_Z|=L_d$.
\end{proposition}

\begin{proof}
Solving $Lx=-u_1$ gives $v=-(1,2^{-1},\dots,2^{2-d},0)$. Since
$\alpha_j=2^{2-j}/(1-2^{1-d})$, we find
$\tau^2=(1-2^{1-d})\sum_{j=1}^{d-1}2^{-j}=(1-2^{1-d})^2$, $a=-(p_0,0)$,
$|p_0|=1$, and $E_B=|p_0|^2+\alpha_d/4>1$. By Lemma~\ref{lem:walk-proj}, each
$z^{(j)}$ has $X=\langle a,P\rangle=-|p_0|^2=-1$ and
$|Y|^2=(|p|^2-1)+\alpha_d(j+\frac{1}{2})^2=\alpha_d((j+\frac{1}{2})^2+\frac{3}{4}[j\text{ odd}])$.
Across $-k\le j\le k-1$, $(j+\frac{1}{2})^2+\frac{3}{4}[j\text{ odd}]$ peaks at
the odd endpoint of $\{-k,k-1\}$ with value
$(k-\frac{1}{2})^2+\frac{3}{4}=((L_d-1)^2+3)/4$. As $\alpha_d=32/(S_d^2-8)$ and
$\rho(S_d^2-8)<1$, Lemma~\ref{lem:diophantine}(d) gives
$(L_d-1)^2+3\le S_d^2-12<S_d^2-9<(1-\rho)(S_d^2-8)$, so $|Y|^2<8(1-\rho)$, and
Proposition~\ref{prop:general-bound} yields $|J_Z|=|J_R|=L_d$.
\end{proof}

When $L_d=2k+1$ is odd ($d$ even: $d=4,6,10,12,14,16,\dots$), we take $e_d=0$,
so $E_B=|p_0|^2=1+\eta>1$, and tilt the cap axis using a vector
$\Psi\in\mathbb{R}^d$ orthogonal to $\hat{p}_0=(\frac{1}{2},\dots,\frac{1}{2},0)$
and $\hat{v}_0=(0,\dots,0,-\frac{1}{4},\frac{1}{2},0)$ under the
$\alpha$-weighted inner product $\langle u,u'\rangle_\alpha=\sum_{i=1}^d\alpha_i u_i u'_i$
to restore $X=-1$. Fix $n\in\mathbb{Z}_{\ge3}$, $s=1/n$, $\rho=2^{-(d+1)}$, and
set $\Psi=(1,-2,0,\dots,0)$, $\omega=3\cdot2^{d-1}$, $c=(2-n,-3,1,0,\dots,0)$
for $d\ge5$, while for $d=4$ set $\Psi=(-3,4,4,0)$, $\omega=168$,
$c=(-n-6,7,0,0)$. Combining these with~\eqref{eq:tridiag-base}, $e_d=0$,
$\eta=s^2\omega/\gamma_d$, and $\alpha_d=(1+\eta)/\gamma_d$ defines the tuple
$T_d$.

\begin{proposition}[Odd-$L_d$ family $T_d$]
\label{prop:odd-layers}
For $d\ge4$ with $L_d=2k+1$ odd, $T_d$ is an admissible design with
$E_B=1+\eta>1$ and $a_d=0$ in which every $z^{(j)}$ has $X=-1$ and
$|Y|^2=\eta+\alpha_d(j^2+\frac{3}{4}[j\text{ odd}])$. Whenever
$9\eta+8\rho\le9/(2^d-2)$ (for example $n=40$ at $d=4$ and
$n=3\cdot2^{\lceil(d+1)/2\rceil}$ for $d\ge5$), all $z^{(j)}$ with $|j|\le k$
satisfy $|Y|^2<8(1-\rho)$, whence $J_Z(I(T_d))=J_R(I(T_d))=\{-k,\dots,k\}$ and
$|J_Z|=L_d$.
\end{proposition}

\begin{proof}
Put $\Theta=-\hat{p}_0+s\Psi$ and $\nu=1+\eta$. Using $\alpha_i=2^{d-i}\alpha_d$,
one checks $\langle\Psi,\Psi\rangle_\alpha=\omega\alpha_d$,
$\langle\Psi,\hat{p}_0\rangle_\alpha=\langle\Psi,\hat{v}_0\rangle_\alpha=0$, and
$\langle\Theta,\Theta\rangle_\alpha=\gamma_d\alpha_d+s^2\omega\alpha_d=\nu^2$.
For $x=\diag(\alpha)\Theta$ we compute
$Lx=2^{d-2}\alpha_d(-1+2s,-3s,s,0,\dots,0)$ ($d\ge5$) and
$\alpha_4(-4-24s,28s,0,0)$ ($d=4$), so $c=\kappa_0 Lx$ with $\kappa_0>0$
($c_1\ne0$ since $n\ge3$). Thus $v=L^{-1}c=\kappa_0\diag(\alpha)\Theta$,
$\tau=\kappa_0\nu\in\mathbb{Q}_{>0}$, $a=\diag(\sqrt{\alpha})\Theta/\nu$
($a_d=0$), and $E_B=\gamma_d\alpha_d=1+\eta$. Because
$\langle\Theta,\hat{p}_0\rangle_\alpha=-\nu$ and
$\langle\Theta,\hat{v}_0\rangle_\alpha=0$, Lemma~\ref{lem:walk-proj} gives
$X=\langle\Theta,y\rangle_\alpha/\nu=-1$ and the formula for $|Y|^2$. On
$|j|\le k$ we have $j^2+\frac{3}{4}[j\text{ odd}]\le k^2+\frac{3}{4}$ (when $k$
is even, odd $j$ satisfy $(k-1)^2+\frac{3}{4}<k^2$), so
Lemma~\ref{lem:diophantine}(c) yields
$\alpha_d(k^2+\frac{3}{4})\le(8-\frac{9}{2^d-2})(1+\eta)$ and hence
$|Y|^2\le8+9\eta-\frac{9(1+\eta)}{2^d-2}<8+9\eta-\frac{9}{2^d-2}\le8(1-\rho)$.
At $d=4,n=40$ we have $9\eta+8\rho=\frac{27}{100}+\frac{1}{4}<\frac{9}{14}$; for
$d\ge5$, $\eta=\frac{6\cdot2^d s^2}{2^d-2}\le7s^2\le\frac{7}{9\cdot2^{d+1}}$
gives $9\eta+8\rho\le\frac{15}{2^{d+1}}<\frac{9}{2^d-2}$.
\end{proof}

\section{Dimension three and tie-free perturbations}
\label{sec:dim-three}

In dimension $d=3$ ($L_3=8$), $S_3^2-(L_3-1)^2=56-49=7$ realizes $7^2+15=2^6$,
and $D_3$ gives $\alpha_3=2/3>32/49$, violating $7<4\sqrt{2}/\sqrt{\alpha_3}$.
Instead, consider the strictly interior three-dimensional design
$\Delta_8^{\mathrm{int}}$ given by
\[
 \alpha=\Bigl(\frac{1143}{500},\ \frac{2381}{2000},\
 \frac{272435648041398272}{455191686337841067}\Bigr),\quad
 (\mu_{21},\mu_{31},\mu_{32})=\Bigl(\frac{12}{25},-\frac{3}{10},-\frac{249}{500}\Bigr),
\]
$e=(-\frac{249}{500},-\frac{249}{500},-\frac{249}{500})$, $c=(270,1000,-467)$,
$\lambda=\frac{9999}{10000}$, and $\rho=\frac{1}{1000}$. Both Lov\'asz
inequalities hold strictly (with slacks $\frac{421}{156250}$ and
$>8.8\times10^{-4}$), $\mu_{ij},e_i\in(-1/2,1/2)$,
$\tau=\frac{16395379}{20000}$, $k_0=2500000$,
$z_E=(-\frac{904119}{3125000},-\frac{186501}{250000},-\frac{249}{500})$, and
$I_8^{\mathrm{int}}:=I(\Delta_8^{\mathrm{int}})$ has slab
$-3528307079\le q_1\le570537671$.

\begin{proposition}[Dimension three]
\label{prop:dim-three}
$I_8^{\mathrm{int}}$ is admissible with $E_B>\frac{101}{100}$ and satisfies
$J_Z(I_8^{\mathrm{int}})=J_R(I_8^{\mathrm{int}})=\{-4,\dots,3\}$ across all
eight conventions of Steps 5--6; hence $L_Z^{(3)*}=L_R^{(3)*}=8$.
\end{proposition}

\begin{proof}
Exact rational evaluation (checked in \texttt{anc/verify\_layers.py}) gives
$E_B=\sum_{i=1}^3\alpha_i e_i^2>\frac{101}{100}$, and for the eight vectors
$z\in\mathbb{Z}^3$ in Table~\ref{tab:dim3-witnesses} every point satisfies
$|X|<\frac{989}{1000}$ and $4(1-\lambda X)(1+\rho X)-|Y|^2>\frac{3}{200}$ (with
minimum slack $\approx0.0152982$ at $j=-4$). By Lemma~\ref{lem:inverse-map},
all eight lattice points $Kz$ belong to $\mathcal{C}$ and all eight conventions
produce the same reduced basis and Babai point;
Proposition~\ref{prop:general-bound} forces $|J_Z|=|J_R|=8$.
\end{proof}

\begin{table}[ht]
\centering
\small
\begin{tabular}{rrrrrr}
\toprule
$j$ & $z$ & $X=\langle a,P\rangle$ & $|Y|^2$ & $4(1-\lambda X)(1+\rho X)$ & slack \\
\midrule
$-4$ & $(-1,-3,-4)$ & $-0.98862749$ & $7.9309527$ & $7.9462508$ & $0.0152982$ \\
$-3$ & $(1,-3,-3)$  & $-0.89957801$ & $6.2450516$ & $7.5911172$ & $1.3460657$ \\
$-2$ & $(-1,-2,-2)$ & $-0.90811700$ & $2.5289683$ & $7.6251739$ & $5.0962056$ \\
$-1$ & $(1,-2,-1)$  & $-0.81906752$ & $2.2853275$ & $7.2699830$ & $4.9846554$ \\
$0$  & $(-1,-1,0)$  & $-0.82760651$ & $1.9679552$ & $7.3040451$ & $5.3360900$ \\
$1$  & $(1,-1,1)$   & $-0.73855703$ & $3.1665747$ & $6.9487968$ & $3.7822222$ \\
$2$  & $(-1,0,2)$   & $-0.74709602$ & $6.2479132$ & $6.9828645$ & $0.7349513$ \\
$3$  & $(0,0,3)$    & $-0.98740763$ & $7.8987884$ & $7.9413864$ & $0.0425980$ \\
\bottomrule
\end{tabular}
\caption{Normalized cap coordinates of the eight witnesses of
$I_8^{\mathrm{int}}$ (rounded from exact rationals; $|X|<989/1000$ and
$\text{slack}>3/200$).}
\label{tab:dim3-witnesses}
\end{table}

\begin{proposition}[Strictly interior designs for $d\ge4$]
\label{prop:tie-free}
For every $d\ge4$ there exists a strictly interior design $\Delta$ whose
realization achieves $|J_Z|=|J_R|=L_d$ across all eight variants of Steps 5--6.
\end{proposition}

\begin{proof}
Starting from $\Delta=D_d$ or $T_d$, first replace $\alpha$ by
$\alpha'=r^2\alpha$ with $r\in\mathbb{Q}\cap(0,1)$, keeping $(\mu,e,c,\lambda,\rho)$
fixed. Then $L'=L$ and $v'=v$, so $\tau'=\tau/r$, $a'=a$, $E_B'=r^2 E_B$, and
every $z\in\mathbb{Z}^d$ has $P'=rP$, $X'=rX$, and $|Y'|^2=r^2|Y|^2$. On the
$L_d$ witnesses $z^{(j)}$ we had $E_B>1$, $X=-1$, $\lambda=1$, and
$|Y|^2<8(1-\rho)$; since $X'=-r\in(-1,0)$ and
$4(1+r)(1-\rho r)-r^2|Y|^2\to8(1-\rho)-|Y|^2>0$ as $r\to1^-$, choosing $r<1$
sufficiently close to~$1$ makes $E_B'>1$ and both inequalities
in~\eqref{eq:cap-membership} strict on all $L_d$ witnesses. Next, from this
scaled design, for small $\varepsilon\in\mathbb{Q}_{>0}$ put
$\mu_{i,i-1}:=-\frac{1}{2}+\varepsilon$ ($i\ge2$) and replace \emph{every}
coordinate of $e$ equal to $-\frac{1}{2}$ by $-\frac{1}{2}+\varepsilon$
(including $e_d$ in $D_d$, since leaving $e_d=-1/2$ would round $\theta_d$ to
$-1$ under downward tie-breaking and drop $E_B$ below~$1$). Define
$\alpha_k:=\alpha_{k-1}(\frac{3}{4}-\mu_{k,k-1}^2+\varepsilon)$ for $k\ge2$, set
$v=L^{-1}c$ and $S=v_1^2/\alpha_1+\sum_{j\ge2}v_j^2/\alpha_j$, pick
$\tau\in\mathbb{Q}_{>0}$ with $|\tau^2-S|\le\varepsilon^2$, and reset
$\alpha_1:=v_1^2/(\tau^2-\sum_{j\ge2}v_j^2/\alpha_j)$ so that
$c^T H^{-1}c=\tau^2$. Because $v_1=c_1\ne0$, $\alpha_1$ changes by
$O(\varepsilon^2)$, preserving the $\varepsilon\alpha_1$ Lov\'asz slack at
$k=2$. By continuity, all finitely many strict inequalities persist for small
$\varepsilon>0$; Lemma~\ref{lem:inverse-map} and
Proposition~\ref{prop:general-bound} complete the proof.
\end{proof}

\begin{proof}[Proof of Theorem~\ref{thm:sharp-counts}]
Proposition~\ref{prop:general-bound} gives $|J_Z(I)|\le|J_R(I)|\le L_d$ for all
$d\ge2$ under all eight variants. Under the baseline rule,
$L_Z^{(2)*}=4<5=L_R^{(2)*}=L_2$ holds with rational attainment
by~\cite[Sect.~7, App.]{Liu2026}. For $d=3$, Proposition~\ref{prop:dim-three}
provides a strictly interior rational input attaining $J_Z=J_R$ of size $L_3=8$
across all eight variants; for $d\ge4$, baseline attainment follows from
Propositions~\ref{prop:even-layers} and~\ref{prop:odd-layers}, and strictly
interior attainment across all eight variants follows from
Proposition~\ref{prop:tie-free}.
\end{proof}

\section{Comparison with the plane and concluding remarks}
\label{sec:dichotomy}

For $z-z_E=\sum_{i=1}^d y_i b_i^*$ write $P=(\sqrt{\alpha_i}\,y_i)_i$, so
$|P|^2=X^2+|Y|^2$ and $P_d=\sqrt{\alpha_d}(j-e_d)$ on level $j$. Put
$\mathcal{M}_\ell=\mathbb{Z}$ for odd $\ell$ and
$\mathcal{M}_\ell=\mathbb{Z}+\frac{1}{2}$ for even $\ell$, set
$\phi_{d,\ell}(e_d)=(\frac{\ell-1}{2}+\dist(e_d,\mathcal{M}_\ell))
\frac{2}{\sqrt{2^d-2+4e_d^2}}$, and let
$\psi_d=\inf_{|e_d|\le1/2}\phi_{d,L_d}(e_d)/(2\sqrt{2})$.

\begin{proposition}[Planar vs.\ higher-dimensional reach along $b_d^*$]
\label{prop:planar-gap}\leavevmode\nopagebreak
\begin{enumerate}[label=(\alph*),itemsep=1pt,topsep=3pt,beginpenalty=10000]
\item Every $(X,Y)\in\CapBody_d(\lambda,\rho)$ satisfies $|Y|\le2\sqrt{2}$, and
$|P|>2\sqrt{2}$ implies $X<-(2\sqrt{2}-2)$ and $|Y|^2>7$. Any admissible input
meeting $\ell$ consecutive levels contains a point of $\mathcal{C}$ with
$|P_d|>\phi_{d,\ell}(e_d)$.
\item $\psi_2=1$: every planar admissible input with $|J_R|=5$ has a point in
$\mathcal{C}$ satisfying $|P_2|>2\sqrt{2}$, so its cap axis cannot be orthogonal
to $b_2^*$.
\item For every $d\ge3$, $\psi_d<1$ ($\psi_d\le(L_d-1)/S_d$ for even $L_d$ and
$\psi_d\le(L_d-1)/\sqrt{S_d^2-8}$ for odd $L_d$). For $d\ge4$, the attaining
choices in Propositions~\ref{prop:even-layers} and~\ref{prop:odd-layers} have
cap axis orthogonal to $b_d^*$ ($a_d=0$) and witnesses satisfying
$|P_d|\le|Y|<2\sqrt{2}$.
\end{enumerate}
\end{proposition}

\begin{proof}
(a) On $[-1,1]$, $(1-\lambda X)(1+\rho X)\le2$ gives $|Y|^2\le8$, while
$|P|^2\le4-4(\lambda-\rho)X+(1-4\lambda\rho)X^2$ is $\le5$ for $X\ge0$ and
$\le(2+|X|)^2$ for $X<0$. Since the midpoint of $\ell$ consecutive integers lies
in $\mathcal{M}_\ell$, an extreme level satisfies
$|j-e_d|\ge\frac{\ell-1}{2}+\dist(e_d,\mathcal{M}_\ell)$, and
$1<\alpha_d(\frac{2^d-2}{4}+e_d^2)$ (Lemma~\ref{lem:lll-estimates}) gives
$|P_d|>\phi_{d,\ell}(e_d)$. (b) On $[0,1/2]$,
$\phi_{2,5}(x)^2=2(2+x)^2/(1+2x^2)$ has derivative of sign $1-4x$ and minimum
$\min\{8,25/3\}=8$; orthogonality of the axis to $b_2^*$ would force
$|P_2|\le|Y|\le2\sqrt{2}$. (c) Evaluate $\phi_{d,L_d}$ at $e_d=-1/2$ ($L_d$
even) or $e_d=0$ ($L_d$ odd, using $4k^2\le S_d^2-20$ from
Lemma~\ref{lem:diophantine}(c)); when $a_d=0$, $X=\langle a,P\rangle$ depends
only on $p$, so Cauchy--Schwarz gives $X^2\le|p|^2$ and hence
$|P_d|\le|Y|<2\sqrt{2}$ on all witnesses in Propositions~\ref{prop:even-layers}
and~\ref{prop:odd-layers}.
\end{proof}

Notice that Proposition~\ref{prop:planar-gap} constrains the directional
coordinate $|P_d|$ rather than $|P|$ (extreme witnesses in
Propositions~\ref{prop:even-layers} and~\ref{prop:odd-layers} do satisfy
$|P|>2\sqrt{2}$, e.g.\ $|P|^2=8.6$ at $j=7$ in $D_5$, while maintaining
$|P_d|\le|Y|<2\sqrt{2}$), whereas excluding five \emph{integer}-occupied levels
in $d=2$ requires the arithmetic analysis of~\cite{Liu2026}.

In contrast to lattice-point counts on parallel cross-sections and directional
arithmetic width along a chosen functional~\cite{KorneenkoMetelskij1993,DeLoeraMarstersONeill2025},
vertex-based layer numbers of lattice-free polytopes~\cite{DezaOnn1995},
minimum-width flatness constants~\cite{KannanLovasz1988,Hurkens1990,CodenottiHallHofscheier2021,AverkovCodenottiFreyerHuang2026},
hyperplane coverings~\cite{BezdekHausel1994}, and reduction-based lattice
size~\cite{HarrisonSoprunova2022}, here $w=U^{-T}u_d$ is fixed by $\delta=3/4$
LLL upon nearest-plane failure, as in integer programming and lattice
enumeration~\cite{Lenstra1983,Kannan1987,FinckePohst1985,SchnorrEuchner1994,AgrellEtAl2002,Eisenbrand2010}.
All bounds here apply to the exact rational single-slab branching procedure of
Section~\ref{sec:setup} (counting occupied or intersected $w$-levels at one
node rather than points per level, branch-tree size, or floating-point
variants); sharp constants for other $\delta\in(1/4,1)$, HKZ or deep-insertion
reduction, or multiple slabs remain open. The ancillary program
\texttt{anc/verify\_layers.py} (pure Python standard library,
\texttt{fractions}) implements Steps 1--8 and Lemma~\ref{lem:inverse-map},
constructs and verifies the explicit rational matrices for
$I_8^{\mathrm{int}}$, $I(T_4)$, and $I(D_5)$, and checks $D_d,T_d$
($4\le d\le16$) together with the eight-convention interior perturbations
($4\le d\le12$).

\paragraph{Acknowledgments and declarations.}
AI tools were used to assist in parts of this work; the author takes full
responsibility for the content and declares no competing interests.

\end{document}